\documentclass[11pt,a4paper]{article}
\usepackage[T1]{fontenc}
\usepackage[utf8]{inputenc}
\usepackage{lmodern}
\usepackage{amsmath,amssymb,amsthm,mathtools}
\usepackage[margin=28mm]{geometry}
\usepackage{booktabs,array,longtable}
\usepackage{float}
\usepackage{enumitem}
\usepackage{microtype}
\usepackage[hidelinks]{hyperref}
\usepackage{url}
\hypersetup{
 pdftitle={Disjoint cycles of different lengths in 3-diregular digraphs with only Hamiltonian cycle factors},
 pdfauthor={Do Duy Hieu},
 pdfsubject={A combinatorial proof for Hamiltonian cycle factors and disjoint directed cycles},
 pdfkeywords={3-diregular digraphs, directed girth, disjoint cycles, Heawood graph}
}
\newtheorem{theorem}{Theorem}[section]
\newtheorem{lemma}[theorem]{Lemma}
\newtheorem{proposition}[theorem]{Proposition}
\newtheorem{corollary}[theorem]{Corollary}
\theoremstyle{definition}
\newtheorem{definition}[theorem]{Definition}
\theoremstyle{remark}

\newcommand{\NoU}{\mathsf{N}}
\newcommand{\allH}{\mathsf{H}}
\newcommand{\Hw}{\mathcal{H}}
\newcommand{\Z}{\mathbb{Z}}
\newcommand{\per}{\operatorname{per}}
\setlist[enumerate]{itemsep=3pt,topsep=5pt}
\setlist[itemize]{itemsep=3pt,topsep=5pt}
\title{Disjoint cycles of different lengths in 3-diregular digraphs\protect\\
with only Hamiltonian cycle factors}
\author{Duy Hieu Do\thanks{Corresponding author. E-mail: \href{mailto:ddhieu@math.ac.vn}{ddhieu@math.ac.vn}.}\\[3pt]
\small Institute of Mathematics, Vietnam Academy of Science and Technology\\
\small Hanoi, Vietnam}
\date{}

\begin{document}
\maketitle
\begin{abstract}
We prove that the Paley tournament on seven vertices is the unique finite
simple 3-diregular digraph whose spanning cycle factors are all Hamiltonian
and in which every pair of vertex-disjoint directed cycles has equal lengths.
In particular, the different-length conclusion holds at directed girth at
least four whenever all cycle factors are Hamiltonian. The proof uses the
structure of det-extremal cubic bipartite incidence graphs, matching extension,
and contraction along a fixed Hamilton factor. Cycle-deletion obstructions
and a Fano incidence identity resolve the resulting configurations. Combined
with the companion result for two-component factors and the known result for
factors with at least three components, the theorem gives two vertex-disjoint
cycles of different lengths in every finite simple 3-diregular digraph of
directed girth at least five.
\end{abstract}



\section{Introduction}\label{sec:intro}

Thomassen~\cite{Thomassen1983} proved that minimum outdegree three forces two
vertex-disjoint directed cycles. Requiring their lengths to differ leads to a
more restrictive packing problem. Henning and Yeo~\cite{HenningYeo2012} established
the different-length conclusion for 4-regular digraphs and conjectured it under
minimum outdegree four. Lichiardopol~\cite{Lichiardopol2014} proved the latter
statement. At degree three, exceptions occur, and additional structure is needed.

For 3-diregular digraphs, Tan~\cite{Tan2017} classified the exceptions
of directed girth three and later proved the different-length
conclusion at girth four~\cite{Tan2020}.

Related extremal results on disjoint directed cycles in tournaments
and bipartite tournaments were obtained by Chen~\cite{Chen2025}.
Here we study simple 3-diregular digraphs under the hypothesis
that every spanning cycle factor is Hamiltonian.

Cycle factors give another way to organize the problem.
He, Cheng and Gao~\cite{HeChengGao2022} treated a factor with at least three
components, apart from an explicitly described family containing digons. The
companion paper~\cite{HieuTwoFactor} proves the conclusion when a factor has
exactly two components and the directed girth is at least five.

We study the remaining case, in which every spanning cycle factor is
Hamiltonian. Let $T_7$ be the Paley tournament on the residues $\mathbb Z_7$,
with
\[
             u\to v\quad\Longleftrightarrow\quad
             v-u\in\{1,2,4\}\pmod7.
\]
This is the digraph denoted by $D_7$ in
\cite[Proposition~3.3]{Abreu2004}. Abreu et al. also constructed an infinite
family of 3-diregular digraphs whose cycle factors are all Hamiltonian
\cite[Proposition~3.5]{Abreu2004}. Our main result identifies $T_7$ as the unique
member of the Hamiltonian-factor class in which every pair of vertex-disjoint
directed cycles has equal lengths, without a girth restriction.

\begin{theorem}\label{thm:classification}
Let $D$ be a finite simple 3-diregular digraph. The following are equivalent.
\begin{enumerate}[label=\textnormal{(\roman*)}]
\item Every spanning cycle factor of $D$ is Hamiltonian, and every two
vertex-disjoint directed cycles of $D$ have equal lengths.
\item $D$ is isomorphic to $T_7$.
\end{enumerate}
\end{theorem}

The tournament $T_7$ contains the directed triangle $(0,1,3)$. Therefore
Theorem~\ref{thm:classification} implies that every finite simple 3-diregular
digraph of directed girth at least four whose cycle factors are all Hamiltonian
contains two vertex-disjoint directed cycles of different lengths. Combining
the classification with the separate factor results gives the following
consequence.

\begin{corollary}\label{cor:general}
Every finite simple 3-diregular digraph of directed girth at least five contains
two vertex-disjoint directed cycles of different lengths.
\end{corollary}
\begin{proof}
A regular bipartite matching argument supplies a spanning cycle factor. If every
factor is Hamiltonian, apply Theorem~\ref{thm:classification}, using the girth
assumption to exclude $T_7$. Otherwise choose a factor
with at least two components. A factor with two components is covered by
\cite[Theorem~1.1]{HieuTwoFactor}; for at least three components, apply
\cite{HeChengGao2022}. The exceptional family in the latter theorem contains
digons and is excluded by the girth assumption.
\end{proof}

The proof of Theorem~\ref{thm:classification} does not use the two-component
factor theorem.
It does use the cycle-deletion lemma established in
\cite[Lemma~2.1]{HieuTwoFactor}; we state its full scope in
Lemma~\ref{lem:deletion} and include its proof in Appendix~\ref{app:deletion}.

For the forward implication, suppose that every cycle factor is Hamiltonian
and every two vertex-disjoint cycles have equal lengths. Perfect
matchings of the bipartite incidence graph correspond to cycle factors, so the
Hamiltonian-factor hypothesis makes all their signs agree. This is true
separately in every incidence component. McCuaig's classification, in the form
stated in Funk, Jackson, Labbate and Sheehan~\cite{Funk2003}, together with their
connectivity-two decomposition, supplies three small incidence configurations.
We retain their actual boundary edges when transferring the decomposition back
to the digraph.

A fixed Hamilton factor partitions the vertices into seven disjoint return
paths, including trivial paths whenever a row and a head have the same original
label. Contracting those paths gives a quotient whose completed incidence matrix
is Heawood. Hall's theorem controls the extension of one or two matching edges.
Combined with the cycle-deletion lemma, a source-component argument excludes
quotient digons. For the vertex leaf, one remaining digon type is ruled out by
an elementary five-vertex extremal lemma. Degree counting then identifies all
the quotients with the Paley tournament on seven vertices or a subgraph missing
one or two specified arcs.

The actual boundary endpoints are localized using short explicit cycles. The
final contradiction for a vertex leaf is supplied by a mandatory predecessor;
for an edge shore it is supplied by two intersecting cycles avoiding one fixed
cycle. For a whole component, seven pairs of disjoint triangles and the Fano
incidence identity force equal return-path sizes. A mandatory extra arc then
shortens a cycle while avoiding a fixed triangle partner. 

Section~\ref{sec:prelim} gives the matching-sign and cycle-deletion consequences.
Section~\ref{sec:decomposition} proves the global incidence reduction.
Section~\ref{sec:hand-tools} supplies the matching and contraction lemmas.
Sections~\ref{sec:vertex}--\ref{sec:edge} exclude the two boundary
configurations, Section~\ref{sec:component} classifies the whole-component case,
and Section~\ref{sec:completion} completes the proof.

\section{Preliminaries}\label{sec:prelim}

All digraphs are finite and nonempty. They have no loops and at most one arc for
each ordered pair of distinct vertices. Opposite arcs are allowed in this
definition; a girth bound of at least three excludes them. All directed cycles and
paths are simple unless specified otherwise. The length of a cycle is its number
of vertices; the length of a path is its number of arcs. A cycle factor is a
spanning subdigraph with one incoming and one outgoing arc at every vertex.
The directed girth is the minimum length of a directed cycle. A digon is a
directed cycle of length two. An oriented graph has no pair of opposite arcs.
A tournament has exactly one arc on every unordered pair of distinct vertices.
The term 3-diregular means that both degrees are three at every vertex.
Except where stated otherwise, $D$ denotes a finite simple 3-diregular
digraph. A girth restriction is imposed only where stated. We use
$\Z_m=\mathbb Z/m\mathbb Z$ for residues modulo a positive integer $m$.

We write $V(G)$ and $E(G)$ for the vertex and edge sets of a graph; for a
digraph, $E(G)$ denotes its arc set. For a vertex set $S$, write $D[S]$ for the
induced digraph and $D-S$ for its
deletion. We abbreviate $D-V(C)$ to $D-C$. The sets of successors and predecessors
of $v$ are $N^+(v)$ and $N^-(v)$. A strongly connected component is \emph{cyclic}
if it contains a directed cycle. An elementary directed cycle means the digraph
consisting of just the arcs of one cycle. We abbreviate strongly connected
component to SCC. An SCC is a \emph{source} if no arc enters it from
its complement. A shore of a cut is one side of its vertex partition.

For a statement $\mathcal P$, its indicator $\mathbf1_{\mathcal P}$ is one
when $\mathcal P$ holds and zero otherwise. In Sections~\ref{sec:prelim}--\ref{sec:component},
we assume
\begin{align}
\NoU:\quad&\text{every two vertex-disjoint cycles have equal lengths},
\label{eq:NoU}\\
\allH:\quad&\text{every spanning cycle factor is Hamiltonian}.
\label{eq:allH}
\end{align}

\subsection{The bipartite incidence graph}

Let $B=B(D)$ have row part $\{v^+:v\in V(D)\}$ and head part
$\{v^-:v\in V(D)\}$, with $u^+v^-\in E(B)$ exactly when $u\to v\in E(D)$.
The two copies of a physical vertex are distinct. The graph $B$ is simple and
cubic, and its perfect matchings correspond bijectively to the cycle factors of
$D$.

For any set $S$ of row vertices, degree counting gives
$3|S|\leq3|N_B(S)|$. Hall's theorem gives a perfect matching. Repeating after
removal of a matching partitions $E(B)$ into three perfect matchings. These
arguments do not require $B$ to be connected. In particular, under $\allH$, the
digraph has a Hamilton cycle and is strongly connected.

\begin{lemma}\label{lem:sign}
Every connected component of $B$ is det-extremal, and $B$ has no four-cycle.
\end{lemma}
\begin{proof}
For a bipartite graph with equally sized row and head parts, the sign of a perfect
matching is the sign of its row-to-head permutation, relative to fixed orders.
The graph is det-extremal if all these signs agree; equivalently its bipartite
adjacency matrix $A$ satisfies $\per(A)=|\det(A)|$.

Every global perfect matching of $B$ has sign $(-1)^{n-1}$, where $n=|V(D)|$,
because its factor is a Hamilton cycle. Fix perfect matchings in all components
except one. Varying the remaining matching changes the global sign by exactly
the local sign ratio. Its local signs must therefore agree.

Colour the edges of $B$ by its three perfect matchings. In a four-cycle, some
colour occurs on two opposite edges. Switching those two edges with the other
pair gives a perfect matching whose permutation differs by a transposition.
The two signs are opposite, contrary to $\allH$.
\end{proof}

Thus two distinct rows of $B$ have at most one common head. This property concerns
the actual incidence graph. A marker edge in a completed decomposition piece is
not an actual arc of $D$.

\subsection{Deleting an arbitrary cycle}

\begin{lemma}[\cite{HieuTwoFactor}, Lemma~2.1]\label{lem:deletion}
Let $D$ be a finite simple strongly connected 3-diregular digraph satisfying
$\NoU$. If $C$ is any directed cycle of length $s$, every cyclic strong component
of $D-C$ is exactly one elementary directed $s$-cycle.
\end{lemma}

The proof in Appendix~\ref{app:deletion} uses neither girth nor a cycle-factor
assumption. It will be applied in the following convenient form.

\begin{corollary}\label{cor:triple}
There do not exist three cycles $H,K,L$ such that $H$ is disjoint from both $K,L$,
while $K,L$ intersect and have different edge sets.
\end{corollary}
\begin{proof}
The intersecting cycles $K,L$ lie in the same cyclic strong component of $D-H$.
That component cannot be elementary, contrary to Lemma~\ref{lem:deletion}.
\end{proof}

The lengths of $K,L$ need not differ in this obstruction.

\section{From det-extremal components to three configurations}
\label{sec:decomposition}

The Heawood graph $\Hw$ is represented throughout by seven row labels and seven
head labels in $\Z_7$, with row $i$ adjacent to heads $i,i+1,i+3$. Its two
bipartite parts are treated separately even if some corresponding physical labels
in $D$ coincide. The seven neighbour triples are the lines of the Fano plane.

\begin{definition}\label{def:motifs}
We use the following incidence configurations.
\begin{enumerate}[label=\textnormal{(\Alph*)}]
\item[\textnormal{(V)}] A \emph{vertex leaf} is an induced copy of $\Hw$ with one
head deleted. It has seven rows, six heads, and three boundary edges whose
external head endpoints are distinct. The form with one row deleted is also
allowed.
\item[\textnormal{(E)}] An \emph{edge shore} is a shore of a two-edge cut with
seven rows and seven heads whose induced subgraph is $\Hw$ minus one edge.
Adding that missing edge completes the shore to $\Hw$; it is called its marker.
\item[\textnormal{(C)}] A \emph{Heawood component} is a whole connected component
of $B$ isomorphic to $\Hw$.
\end{enumerate}
\end{definition}

We first show that some configuration in Definition~\ref{def:motifs} must occur.
The separate component case is necessary: strong connectivity of $D$ does not
imply connectedness of $B$.

\subsection{The structural inputs}

A \emph{vertex sum} of disjoint cubic bipartite graphs deletes a head vertex of
one and a row vertex of the other, and joins their three neighbour sets by a
matching. A \emph{proper Heawood vertex-sum graph} is obtained using at least two
copies of $\Hw$.

We use McCuaig's classification in the form stated in
\cite[Theorem~2.2]{Funk2003}: a simple three-connected cubic bipartite graph is
det-extremal precisely when it is a vertex-sum graph of Heawood copies.

We also use the connectivity-two decomposition of~\cite{Funk2003}. In a
two-connected cubic bipartite graph $J$, partition the vertices according to the
existence of three edge-disjoint joining paths. Contracting the classes gives a
cactus $T$, a connected multigraph whose blocks are circuits, including parallel
two-edge circuits. A leaf circuit is a circuit block meeting the other blocks at
at most one cut vertex. At each cactus vertex, complete its induced piece by adding
one marker for each pair of its incident edges belonging to a common circuit.
The marker endpoints are the original vertices incident with that pair of cut
edges.
The completed pieces are simple three-connected cubic bipartite graphs or
three-bonds, where a three-bond has two vertices and three parallel edges.
By \cite[Theorem~2.3]{Funk2003}, a piece at a cactus vertex of degree two is
det-extremal whenever $J$ is det-extremal. It has exactly one marker. These are
the only parts of the structural classification needed below.

\begin{lemma}\label{lem:two-leaves}
Every proper Heawood vertex-sum graph contains two vertex-disjoint vertex leaves,
each with three distinct external endpoints. Consequently, for any designated
edge $e$, one of these leaves has no internal edge equal to $e$.
\end{lemma}
\begin{proof}
In the sum of two Heawood copies, the two deleted-vertex halves have the stated
properties. Induct on the construction. Write a larger graph as the sum of
$J_1,J_2$, deleting $x_i$ in $J_i$. If $J_i$ is a single Heawood graph, use
$J_i-x_i$. Otherwise choose one of the two disjoint induction leaves avoiding
$x_i$; at most one contains $x_i$.

No internal leaf edge is changed. If $x_i$ was an external endpoint of the chosen
leaf, only one boundary edge used it, because the three external endpoints were
distinct. Its new endpoint lies in the other disjoint summand, while the other
two endpoints remain in $J_i$. Distinctness is preserved. Choosing one leaf from
each side gives two disjoint leaves after the sum. This applies also when the
deleted vertex is adjacent to a seam from an earlier sum.

A designated edge can be internal to at most one of two vertex-disjoint leaves.
\end{proof}

\begin{proposition}\label{prop:global-motif}
Every connected component of $B$ supplies a configuration V, E or C of
Definition~\ref{def:motifs} using actual incidence edges.
\end{proposition}
\begin{proof}
Let $J$ be a component. It is det-extremal by Lemma~\ref{lem:sign}. It has no
bridge: on a one-edge-cut shore with row set $R$ and head set $S$, subtraction of
degree sums gives $3(|R|-|S|)=\pm1$. A cut vertex in a cubic connected graph
would have a component attached by a single incident edge, giving a bridge.
Thus $J$ is at least two-connected.

If $J$ is three-connected, McCuaig's classification gives either $J=\Hw$, which
is C, or a proper Heawood vertex-sum graph. Lemma~\ref{lem:two-leaves} gives V
in the latter case.

Otherwise its decomposition cactus is nontrivial. Choose a non-cut vertex $t$ of
a leaf circuit of the cactus. Its cactus degree is two, also when the circuit is
formed by two parallel edges. The completed piece $J_t$ has exactly one marker
$e$ and is det-extremal. It is not a three-bond, since deleting its only marker
would leave two parallel actual edges. It is therefore simple three-connected,
so the same classification applies.

If $J_t=\Hw$, its actual induced piece is $\Hw-e$. The marker ends belong to
opposite bipartite parts. Hence the actual piece has seven rows and seven heads
and two boundary edges, giving E.

If $J_t$ is a proper sum, choose a vertex leaf avoiding $e$ internally, using
Lemma~\ref{lem:two-leaves}. Its internal edges are actual. If $e$ is not on its
boundary, all boundary edges are actual as well. If $e$ crosses its boundary,
replace it by the corresponding actual cut edge at the same leaf endpoint. The
new external endpoint is outside the whole piece; the other two external
endpoints stay inside the piece and remain distinct. The opposite end of $e$ is
outside the leaf, so the other actual cut edge adds no leaf boundary edge. We
again obtain V, with its three distinct actual outside endpoints.
\end{proof}

\section{Matching extension and path contraction}\label{sec:hand-tools}

For each configuration let $A,Y$ be its row and head label sets in the original
digraph. We use
\begin{equation}\label{eq:partition}
 I=A\cap Y,\quad P=A\setminus Y,\quad Q=Y\setminus A,\quad
 W=V(D)\setminus(A\cup Y).
\end{equation}
These are intersections of original vertex labels, not of the two disjoint
bipartite parts. A head label in $I$ will have a return path of length zero.
Paths of length zero are retained throughout the argument.

We will use two elementary matching facts about the Heawood graph and one
consequence of the cycle-deletion lemma. They give structural restrictions on the path quotients used below.

\begin{lemma}\label{lem:heawood-extension}
Let $H=\Hw$ and let $e=a^+b^-$ be one of its edges. Put $L=H-e$, and write
$X_a=N_L(a^+)$ and $Y_b=N_L(b^-)$ for the two-element neighbour sets of
its deficient row and head, respectively.
\begin{enumerate}[label=\textnormal{(\roman*)}]
\item Every two independent edges of $H$ extend to a perfect matching of $H$.
\item Every edge of $L$ extends to a perfect matching of $L$.
\item Two independent edges of $L$ extend to a perfect matching unless they
use both heads in $X_a$ without using row $a^+$, or use both rows in $Y_b$ without
using head $b^-$. In either of these exceptional situations extension is
impossible.
\end{enumerate}
\end{lemma}
\begin{proof}
For a set $R$ of $k$ Heawood rows, the union of its neighbourhoods has size
at least
\[
\begin{array}{c|rrrrrr}
k&1&2&3&4&5&6\\ \hline
|N_H(R)|&3&5&6&6&7&7.
\end{array}
\]
The first three bounds follow from the Fano incidences: every row has three
neighbours, and two distinct rows meet in one head. The bound for four rows
follows from that for three. Five rows cannot avoid a head, since exactly four
rows avoid any specified head. This also gives the last bound.

We need a refinement at four rows. If their union has six heads, let $z$ be the
missing head. The rows are exactly the four rows not incident with $z$. Every
other head belongs to exactly two of these rows: of its three incident rows,
exactly one also contains $z$. Thus deleting $e$ does not decrease this
six-head union.

For (i), prescribe the two edges and delete their two rows and heads. Subtracting
two from the bounds for $1\leq k\leq5$ leaves at least $k$ neighbours for every
remaining row set. Hall's theorem applies.

For (ii), prescribe one edge of $L$. A remaining singleton still has a neighbour,
because the minimum degree of $L$ is two. For $2\leq k\leq5$, subtracting at
most one lost marker neighbour and the one prescribed head from the displayed
bounds leaves at least $k$. Six remaining rows still meet every original head
after deleting $e$: the head $b^-$ originally had three neighbours and at most
one row was removed. Deleting the prescribed head leaves six. Hall again applies.

For (iii), prescribe two independent edges of $L$. A singleton fails Hall only
if it is $a^+$ and both its neighbours have been removed, the first exception.
The bounds for two and three rows, after losing at most one marker neighbour
and two prescribed heads, give respectively two and three neighbours. For four
rows, a seven-head union leaves at least four; a six-head union loses no head
when $e$ is deleted, by the refinement, and also leaves at least four.

For five rows the original union is all seven heads. If deleting $e$ loses a
head, it is $b^-$, and its two other incident rows must be precisely the two
prescribed rows. If a prescribed edge uses $b^-$, that head was already deleted,
and at least five neighbours remain. Otherwise this is the second exception.
If deleting $e$ loses no head, five neighbours remain immediately. These are all
the row sets to be tested by Hall's theorem. The two stated exceptions isolate
the deficient row or head and therefore really prevent extension.
\end{proof}

\begin{lemma}\label{lem:path-projection}
Suppose a directed relation $F$, temporarily allowing loops, is represented in the actual digraph $D$ by pairwise
disjoint nonempty directed paths $S_v$, one for each $v\in V(F)$, with initial
vertex $y_v$ and terminal vertex $p_v$. A path may have length zero. Each arc
$v\to w$ of $F$ is represented by the actual arc $p_v\to y_w$.
\begin{enumerate}[label=\textnormal{(\roman*)}]
\item Every simple cycle in $F$ expands to an actual simple cycle. Disjoint
cycles expand to vertex-disjoint cycles. With $w_v=|V(S_v)|$, its length is the
sum of the positive weights $w_v$ on its vertices.
\item If $C$ is a cycle of $F$, every cyclic strong component of $F-V(C)$ is
elementary under the standing assumptions on $D$.
\end{enumerate}
\end{lemma}
\begin{proof}
The first assertion follows directly by traversing the representing arcs and
the disjoint paths. A quotient loop expands in the same way; a trivial
representing path would instead give an actual forbidden loop in $D$.
For (ii), expand $C$ to an actual cycle $\widehat C$.
Every vertex in a cyclic strong component of $F-V(C)$ lies on a quotient cycle,
so all its representing paths belong to one cyclic strong component of
$D-\widehat C$. Lemma~\ref{lem:deletion} makes the latter elementary. Thus no
terminal $p_v$ in the quotient component can have two outgoing representing
arcs inside it. A finite cyclic strong component with outdegree at most one
is exactly an elementary cycle.
\end{proof}

The paths in Lemma~\ref{lem:path-projection} need not cover the full digraph.
Unknown additional actual arcs do not affect the conclusion, since they cannot
remove the displayed cycles or turn a non-elementary known strong subgraph into
an elementary actual strong component.
The same elementary-component conclusion is preserved by any further vertex
deletions or passage to a subgraph: a cyclic strong subgraph of an elementary
cycle must be that entire cycle.
In the applications below, $\allH$ governs which local matchings must yield
Hamilton factors, while $\NoU$ controls the cyclic SCCs after a cycle is
deleted.

\subsection{Two properties of the seven-vertex tournament}

\begin{lemma}\label{lem:paley}
Let $T$ be a regular tournament on seven vertices in which each pair of distinct
vertices has exactly one common outneighbour. Then its vertices can be labelled
by $\mathbb Z_7$ so that
\[
                  u\to v\quad\Longleftrightarrow\quad
                  v-u\in\{1,2,4\}\pmod7.
\]
\end{lemma}
\begin{proof}
Fix a vertex $v$ and write $O=N^+(v)$ and $J=N^-(v)$. Each has three vertices.
For every $a\in O$, the number of its outneighbours in $O$ equals the number of
common outneighbours of $v,a$, namely one. Thus $O$ is a directed triangle; label
it $a_i\to a_{i+1}$ with indices modulo three.

Each $b\in J$ has exactly one outneighbour in $O$, by the same common-neighbour
property. Each $a_i$ has two outneighbours in $J$, since it has one in $O$ and
does not enter $v$. Therefore the arcs from $J$ to $O$ form a perfect matching;
label them $b_i\to a_i$. Every $b_i$ enters $v$, has one successor in $O$, and
has total outdegree three. Hence $J$ is a directed triangle, with orientation
$b_i\to b_{i+\epsilon}$ for $\epsilon=1$ or $-1$.

If $\epsilon=1$, the vertices $a_i,b_{i+1}$ have both $a_{i+1}$ and $b_{i-1}$
as common outneighbours, a contradiction. Thus $\epsilon=-1$. The labelling
\[
 v=0,\qquad(a_0,a_1,a_2)=(1,2,4),\qquad(b_0,b_1,b_2)=(6,5,3)
\]
gives exactly the stated tournament, since the preceding argument specifies
all its arcs.
\end{proof}

\begin{lemma}\label{lem:triangle-pairs}
In the tournament of Lemma~\ref{lem:paley}, put
\[
 L_i=\{i,i+1,i+3\},\qquad L'_i=\{i+2,i+4,i+5\},
 \qquad i\in\mathbb Z_7.
\]
Each pair $L_i,L'_i$ consists of two vertex-disjoint directed triangles.
Every pair of distinct vertices is contained in exactly one of the triangles
$L_i$. If real numbers $w_0,\ldots,w_6$ satisfy
\begin{equation}\label{eq:C-triangle-weights}
                  \sum_{v\in L_i}w_v=\sum_{v\in L'_i}w_v
                  \quad(i\in\mathbb Z_7),
\end{equation}
then all seven numbers are equal.
\end{lemma}
\begin{proof}
The orientations of the triangles follow from the steps $1,2,4$. The sets $L_i$
form the seven lines of a Fano plane: every vertex belongs to three and every
pair to one. This also follows directly because the six ordered nonzero
differences between members of $\{0,1,3\}$ are all the nonzero residues modulo
seven.

Let $\bar w=\frac17\sum_vw_v$ and $z_v=w_v-\bar w$. Since $L_i,L'_i$ partition
all vertices except $i+6$, equations~\eqref{eq:C-triangle-weights} imply
\[
                      2\sum_{v\in L_i}z_v=-z_{i+6}.
\]
The Fano incidence counts give
\begin{align*}
 \sum_i\left(\sum_{v\in L_i}z_v\right)^2
 &=3\sum_vz_v^2+2\sum_{u<v}z_uz_v\\
 &=2\sum_vz_v^2+\left(\sum_vz_v\right)^2
 =2\sum_vz_v^2.
\end{align*}
Squaring the preceding equalities and summing gives
$8\sum_vz_v^2=\sum_vz_v^2$. Thus every $z_v=0$.
\end{proof}

\section{Excluding a Heawood vertex leaf}\label{sec:vertex}

\begin{proposition}\label{prop:V}
Under the standing assumptions, the incidence graph has no Heawood
vertex leaf with three distinct external endpoints.
\end{proposition}

It suffices to treat a leaf with one head removed; reversal gives the other
orientation. Let $A$ be its seven physical row vertices and $Y$ its six physical
heads. Label its completed incidence graph by
\[
 N(r)=\{r,r+1,r+3\}\quad(r\in\mathbb Z_7),
\]
with missing head zero. The three cut rows are $0,4,6$. Write their actual
outgoing boundary arcs as $0\to\gamma$, $4\to\beta$, $6\to\delta$, where
$\gamma,\beta,\delta$ are distinct and lie outside $Y$.

\subsection{The seven-vertex quotient}

Every perfect matching uses precisely one boundary edge, by row/head balance.
In a three-edge-colouring the three boundary edges therefore have different
colours. Choose the Hamilton factor $M$ containing $0\to\gamma$.

Starting at each actual head $h\in Y$, follow $M$ until its first $A$-vertex.
When $h\in A$, take the length-zero path. For the formal head zero, start instead
at $\gamma$, again taking a zero path if $\gamma\in A$. The seven terminal
vertices in $A$ are distinct. The nonterminal portions of these paths are disjoint
and partition all vertices outside $A$. Denote the terminal row of path $h$ by
$f(h)$. Thus $f$ is a permutation of $\mathbb Z_7$.

Replacing each actual incidence arc by its selected head-return path gives the
quotient
\begin{equation}\label{eq:V-quotient}
 r\longrightarrow f(h)\quad(h\in N(r)),
 \qquad\text{with }h=0\text{ retained only when }r=0.
\end{equation}
Call this directed relation $Q_f$; at this stage it may have loops.
The path-bag lifting observations of Section~\ref{sec:hand-tools}
apply, including zero-length head-return paths. Disjoint row supports give
disjoint expanded cycles. A quotient loop either expands to an actual cycle
or would be an actual loop if its return path were zero; the latter is already
forbidden by simplicity.

Write $a$ for the selected cut row, $b=f(0)$ for the terminal label of its
selected head-return path, and $r,s$ for the other two cut rows. At this stage
$a=0$ and $\{r,s\}=\{4,6\}$ in the incidence coordinates, but we will relabel
later. The quotient $R=Q_f$ has nineteen arcs. Its indegrees are three except
for $b$, whose sole predecessor is $a$; its outdegrees are three except for
$r,s$, whose outdegrees are two. Adding the two absent arcs $r\to b$, $s\to b$
completes its incidence graph to $\Hw$. In particular both its actual incidence
graph and this completion are four-cycle-free. Since $M$ visits all seven row
vertices, $a\ne b$.

Every perfect matching in the completed incidence graph containing the selected
edge $a^+b^-$ avoids the two absent edges into $b^-$. Replacing the local
matching while retaining the fixed return paths therefore gives an actual
factor and must give a seven-cycle in the quotient. We use the two-edge
extendibility of $\Hw$ from Section~\ref{sec:hand-tools} only for such prescribed
pairs of disjoint incidence edges.

\subsection{A structural orientation of the quotient}

\begin{lemma}\label{lem:V-five-vertex}
Let $F$ be an oriented graph on five vertices, with maximum outdegree at most
three, a four-cycle-free incidence graph, and every cyclic SCC elementary.
Suppose $b$ has indegree zero and every other vertex has positive indegree.
Then $|E(F)|\leq9$. Equality is possible only when $F$ consists of a directed
triangle $K$, the source $b$, and a vertex $t$, with all three arcs $b\to K$,
all three arcs $K\to t$, and no arc $b\to t$.
\end{lemma}
\begin{proof}
If $F$ is acyclic, the topological outdegree bounds are $3,3,2,1,0$.
Their total is nine. Equality would make the second vertex enter all three
later vertices, while the first enters at least two of those same three, an
incidence four-cycle. Hence the acyclic case has at most eight arcs.

Otherwise a cyclic SCC $K$ is elementary and has at least three vertices.
The source $b$ is not in it, and there is only one cyclic SCC. If $|K|=4$,
only $b$ lies outside, and there are at most three additional arcs into $K$,
for at most seven arcs altogether.

If $|K|=3$, write $t$ for the remaining vertex. Arcs between $t$ and $K$ cannot
point in both directions, or their SCC would be non-elementary. If some arc
$t\to K$ occurs, $b\to t$ is necessary for $t$'s positive indegree. Put
$d=|N^+(b)\cap K|$ and $e=|N^+(t)\cap K|$. Then $d\leq2$ and $d+e\leq4$,
since a larger sum on the three heads in $K$ would repeat two heads. Thus
$|E(F)|\leq3+1+d+e\leq8$. The case with no arc joining $K,t$ has the same bound.

It remains that the arcs point from $K$ to $t$. Put $d=|N^+(b)\cap K|$,
$e=|N^-(t)\cap K|$, and let $\varepsilon$ indicate $b\to t$.
If $\varepsilon=0$, the count is at most $3+d+e\leq9$, with equality exactly
in the stated form. If $\varepsilon=1$, every triangle row whose cycle successor
belongs to $N^+(b)$ is forbidden from entering $t$, since otherwise it shares
those two heads with $b$. Hence $e\leq3-d$, giving
$|E(F)|\leq3+1+d+e\leq7$.
\end{proof}

\begin{lemma}\label{lem:V-quotient-Paley}
The completed quotient is a regular tournament isomorphic to the Paley
tournament on seven vertices. Its labels can be chosen so that $a=0$, $b=1$,
$\{r,s\}=\{4,6\}$, and
\[
 R:\quad u\longrightarrow u+1,u+2,u+4,
 \qquad\text{with }4\to1,\ 6\to1\text{ omitted}.
\]
\end{lemma}
\begin{proof}
First there is no quotient loop. The vertex $b$ has no loop, since its sole
predecessor is $a\ne b$. A loop at $v\notin\{a,b\}$ is disjoint from the
prescribed incidence edge $a^+b^-$. By two-edge extendibility these two edges
belong to a completed Heawood matching containing $a^+b^-$. Its quotient factor
has a fixed point and cannot be Hamiltonian, a contradiction.

If there were a loop at $a$, delete its expanded actual cycle and consider
$R-\{a,b\}$. Each of the five remaining heads had indegree three and retains
at least one predecessor. Its source SCC is therefore cyclic. No loop remains
there, so that SCC has at least two vertices, and the cycle-deletion lemma
makes it elementary. Every vertex in this source SCC has just one predecessor
inside it and none in the other remaining components. Its other two
predecessors must be $a,b$. Two heads then repeat the predecessor pair $a,b$,
a forbidden incidence four-cycle. Thus no loop is possible.

A digon $\{a,b\}$ is ruled out by the same source-SCC argument after deleting
its actual expansion and considering $R-\{a,b\}$. Next suppose a digon $U$
avoids $a,b$. In $R-U$, ordinary heads retain positive indegree and $b$ retains
its predecessor $a$. A source SCC is cyclic and elementary. It cannot contain
two ordinary heads, since each would need the pair $U$ as its other two
predecessors. It is therefore a digon containing $b$. Its other vertex must be
$a$, the sole predecessor of $b$, yielding the already excluded digon
$\{a,b\}$. A digon containing $b$ but not $a$ is impossible for the same
sole-predecessor reason.

The only remaining possible digon is $\{a,v\}$ with $v\ne b$. Let
$F=R-\{a,v\}$. Its vertex $b$ has indegree zero and every other remaining
vertex retains a predecessor. It has no loop, and any digon in it would avoid
$a,b$, so it is oriented. Its cyclic SCCs are elementary after deletion of the
expanded actual digon. Exact degree counting gives
\[
 |E(F)|=19-\bigl(6-\mathbf1_{v\in\{r,s\}}\bigr)-6+2
       =9+\mathbf1_{v\in\{r,s\}}.
\]
Lemma~\ref{lem:V-five-vertex} forces nine arcs and its equality form. Its sink
$t$ has all its $R$-successors in $\{a,v\}$. Thus $t$ is a deficient row $r$ or
$s$ and has exactly those two successors. In the completed Heawood incidence
matrix it also enters $b$. Row $a$ already enters $b$ and $v$, by its selected
arc and the digon. Rows $a,t$ share the two heads $b,v$, an incidence
four-cycle in the completion. This excludes the last digon.

The oriented graph $R$ has nineteen arcs on seven vertices, so it has just two
missing unordered pairs. If $b$ were deficient, its total degree would be
three, leaving three missing pairs incident with it, impossible. Otherwise $b$
has total degree four, $r,s$ have total degree five, and every other vertex has
total degree six. The missing pairs are precisely $\{r,b\},\{s,b\}$.
Adding their prescribed arcs gives a regular tournament with Heawood incidence,
which is the Paley tournament by Lemma~\ref{lem:paley}. Its affine automorphisms
$u\mapsto cu+d$, $c\in\{1,2,4\}$, send the selected arc to $0\to1$.
The other two predecessors of $1$ are $4,6$, as required.
\end{proof}

After relabelling, let $A_u$ denote the actual row vertex with quotient label
$u$. In path and cycle descriptions, a numerical row label $u$ denotes $A_u$.
Write $R_u$ for the head-return path ending at $A_u$, including that
terminal vertex. Its other vertices lie outside $A$; a zero path consists just
of $A_u$. Let $T$ denote the completed Paley tournament. The seven bags partition $V(D)$. In the new coordinates the selected
cut $0\to\gamma$ enters the first vertex of $R_1$, while the other actual cut
arcs are $4\to\beta$, $6\to\delta$. Every other bag begins at a head
in $Y$, including a trivial bag.

\subsection{Locating the two other cut heads}

\begin{lemma}\label{lem:V-cut-heads}
Both $\beta$ and $\delta$ lie strictly after $\gamma$ on $R_1$.
In particular $\gamma\notin A$.
\end{lemma}
\begin{proof}
First suppose $\beta$ belongs to the bag $R_u$ with
$u\notin N_T^+(4)=\{1,5,6\}$. For $u=4$, the arc $4\to\beta$ followed to
$A_4$ gives a cycle. For $u=0,2,3$, follow the same cut arc and bag suffix to
$A_u$, then the existing quotient arc $u\to4$. This gives a cycle with bag
support $\{4,u\}$. The first four rows of Table~\ref{tab:V-wrong-targets}
give two distinct intersecting cycles avoiding that support. They form a
forbidden triple with the new cycle. If $\beta=A_4$, the proposed direct loop
is already impossible by simplicity. The last four rows give the identical
argument for $\delta$, excluding $u\notin N_T^+(6)=\{0,1,3\}$.

\begin{table}[tb]
\centering
\caption{Wrong target bags. The cycle made by the new cut edge avoids the
listed intersecting cycles $K,L$.}\label{tab:V-wrong-targets}
\begin{tabular}{cccc}
\toprule
Cut row & Wrong terminal $u$ & $K$ & $L$\\
\midrule
4&0&$(2,3,5)$&$(3,5,6)$\\
4&2&$(0,1,3)$&$(0,1,5)$\\
4&3&$(0,1,5)$&$(0,2,6)$\\
4&4&$(0,1,3)$&$(0,1,5)$\\
6&2&$(0,1,3)$&$(0,1,5)$\\
6&4&$(0,1,3)$&$(0,1,5)$\\
6&5&$(0,1,3)$&$(0,2,3)$\\
6&6&$(0,1,3)$&$(0,1,5)$\\
\bottomrule
\end{tabular}
\end{table}

Next $\beta$ cannot belong to $R_5$ or $R_6$. Each such bag already receives
an actual incidence arc from row $A_4$. Its first vertex is a head in $Y$, whereas
$\beta\notin Y$. Thus $\beta$ is strictly later in that bag. Using the new cut
arc instead of the original incidence arc and initial bag prefix gives a strictly shorter
cycle. Table~\ref{tab:V-shortcuts} supplies a triangle whose ordinary expansion
and shortcut expansion both avoid the same partner triangle. By $\NoU$ their
lengths would both equal that partner's length, a contradiction. The same
argument excludes $\delta\in R_0\cup R_3$.

\begin{table}[tb]
\centering
\caption{Strict shortcuts with a disjoint partner.}\label{tab:V-shortcuts}
\begin{tabular}{cccc}
\toprule
Cut row & Already used bag & Triangle to shorten & Disjoint partner\\
\midrule
4&5&$(4,5,2)$&$(0,1,3)$\\
4&6&$(4,6,0)$&$(2,3,5)$\\
6&0&$(6,0,4)$&$(2,3,5)$\\
6&3&$(6,3,4)$&$(0,1,5)$\\
\bottomrule
\end{tabular}
\end{table}

Therefore both heads lie in $R_1$. They are distinct from its first vertex
$\gamma$, so both lie strictly after it. A zero bag $R_1=\{A_1\}$ would give
no such head. Hence $\gamma\notin A$.
\end{proof}

\subsection{The missing incoming degree at the first point}

\begin{proof}[Proof of Proposition~\ref{prop:V}]
All rows in $A$ have their three outgoing arcs already specified by the leaf and
its three actual cut arcs. Only $0\to\gamma$ is known to enter $\gamma$:
Lemma~\ref{lem:V-cut-heads} places the other two cut heads strictly later on
$R_1$. Exact indegree three requires an additional arc $x\to\gamma$. Its tail
is outside $A$, and is not $\gamma$ by simplicity. Thus $x$ lies in the
nonterminal portion of a unique bag $R_u$.

If $u=1$, following $R_1$ from $\gamma$ to $x$ and then $x\to\gamma$ gives a
cycle $H$ wholly inside the nonterminal part of that bag. The known triangles
$(2,3,5)$ and $(2,4,5)$ avoid this whole bag and are distinct and intersecting.
Corollary~\ref{cor:triple} forbids this.

For $u\ne1$, Table~\ref{tab:V-missing-input} constructs two cycles $K,L$ and a
common disjoint partner $H$. In its second column, the final arrow to $x$ means
the ordinary incidence arc followed only to $x$ along the target bag. Let $\Pi$
be this path from $A_1$ to $x$. The cycle $K$ follows $\Pi$, uses $x\to\gamma$,
and then follows $R_1$ to $A_1$. For $L$, first follow $\Pi$, then finish the suffix of $R_u$ from $x$
to $A_u$, follow the continuation in the third column, and then the indicated
suffix of $R_1$ to $A_1$.

\begin{table}[tb]
\centering
\caption{Every other bag containing a proposed predecessor $x$.}\label{tab:V-missing-input}
\begin{tabular}{clll}
\toprule
$u$ & Path $\Pi$ to $x$ & Continuation from $A_u$ & Partner $H$\\
\midrule
0&$1\to3\to x$&$0\to\gamma$, then $R_1$&$(2,4,5)$\\
4&$1\to2\to x$&$4\to\beta$, then $R_1$&$(3,5,6)$\\
6&$1\to2\to x$&$6\to\delta$, then $R_1$&$(0,4,5)$\\
2&$1\to x$&$2\to4\to\beta$, then $R_1$&$(3,5,6)$\\
3&$1\to x$&$3\to4\to\beta$, then $R_1$&$(0,2,6)$\\
5&$1\to x$&$5\to6\to\delta$, then $R_1$&$(0,2,3)$\\
\bottomrule
\end{tabular}
\end{table}

All listed ordinary quotient arcs belong to $R$; its only omitted arcs are
$4\to1$ and $6\to1$, whose actual replacements are used precisely where
specified. The cycles are simple by disjointness of the bags. Their row
supports for $L$ are, in order,
\[
 \{0,1,3\},\quad\{1,2,4\},\quad\{1,2,6\},\quad
 \{1,2,4\},\quad\{1,3,4\},\quad\{1,5,6\}.
\]
The listed partner supports avoid these sets; every vertex of $K$ lies in the
same bags. Thus $H$ avoids both $K,L$, while they meet at $A_1$. For $u=0$ they
differ by whether they contain $A_0$. In every other row, $K$ enters $R_1$ at
$\gamma$, while $L$ enters at $\beta$ or $\delta$, strictly later. Hence they
are distinct, even when other head-return paths have length zero.
Corollary~\ref{cor:triple} excludes all six cases.

No possible extra predecessor of $\gamma$ remains, contrary to indegree three.
This proves the head-deleted case. Reversing all arcs proves the row-deleted
case and completes the proposition.
\end{proof}

\section{Excluding a balanced Heawood-minus-edge shore}\label{sec:edge}

\begin{proposition}\label{prop:E}
Configuration E cannot occur under the standing hypotheses.
\end{proposition}

Let the actual boundary arcs be $\alpha\to\beta$ and $\gamma\to\eta$.
The missing marker joins the deficient row $\alpha^+$ to the deficient head
$\eta^-$. It will be used only as an incidence edge in a completion.

\subsection{The seven-path quotient}

A perfect matching crosses the balanced two-edge cut in both edges or neither.
In a three-edge-colouring of the cubic incidence graph, two of the three
matchings therefore avoid both cut edges. Choose one, whose factor $M$ is
Hamiltonian. Each shore head in $I=A\cap Y$ has the trivial return path to its
physical row vertex. Each head in $Q=Y\setminus A$ starts a selected outside
path ending in a unique row of $P=A\setminus Y$. These paths cover the remaining
vertices, since $M$ has no separate cyclic component.

Together these assignments define a bijection $f$ from all seven head labels to
all seven row labels. Let $S_v$ be the return path assigned to the head
$f^{-1}(v)$, including its terminal row $p_v$. Its initial head is denoted $y_v$.
The seven sets $B_v=V(S_v)$ are disjoint, nonempty, and partition $V(D)$.
In particular, coincident row and head labels give paths of length zero.

Replace each shore arc $p_r\to y_v$ by $r\to v$, obtaining a directed
relation $R$ on seven vertices, possibly with loops. Its outdegrees are three except at $\alpha$, where they are two;
its indegrees are three except at $b=f(\eta)$, where they are two. Adding the
missing incidence edge $\alpha\to b$ completes its bipartite incidence matrix
to Heawood. Every perfect matching of the actual Heawood-minus-edge shore, combined
with the fixed outside paths, is an actual factor. Consequently all its quotient
permutations are seven-cycles.

\begin{lemma}\label{lem:edge-quotient}
The quotient $R$ has no loop or digon. Its missing incidence edge completes it
to a regular tournament on seven vertices with exactly one common outneighbour
for every pair of vertices.
\end{lemma}
\begin{proof}
By Lemma~\ref{lem:heawood-extension}(ii), a quotient loop would extend to a
non-Hamiltonian factor. Thus no loop occurs. By part (iii), a digon can occur
only on one of the pairs
\[
             U=N_R^+(\alpha),\qquad V=N_R^-(b).
\]
The vertex $b$ belongs to neither pair: $\alpha\to b$ is absent, and loops
are absent. Reversing all arcs if needed, suppose $U=\{u,v\}$ is a digon.

If $V=U$, the completed Heawood row $\alpha$ contains $u,v,b$, while row $u$
contains $v,b$. This is a four-cycle in Heawood, impossible. Hence $V\ne U$.
Every vertex of $R-U$ has an incoming neighbour there. Ordinary heads retain
one of their three predecessors after two rows are deleted, and the exceptional
head $b$ retains one because $V\ne U$.

Take a source strong component $T$ of $R-U$. It is cyclic, since the minimum
indegree of $R-U$ is at least one and there are no loops. The deleted digon
expands to an actual cycle. By Lemma~\ref{lem:path-projection}, the cyclic
component $T$ is elementary. An ordinary head in $T$ therefore has at most one
predecessor in $T$, and it has no predecessor in another component of $R-U$,
because $T$ is a source. Its other two shore predecessors must be $u,v$.
There cannot be two ordinary heads in $T$, as they would repeat that predecessor
pair and give an actual incidence four-cycle. Thus the cyclic component $T$
has exactly two vertices and includes $b$. It is a digon containing $b$, which
is neither $U$ nor $V$. Lemma~\ref{lem:heawood-extension}(iii) extends it to a
non-Hamiltonian factor, again a contradiction.

The oriented graph $R$ has twenty arcs on seven vertices, so exactly one
unordered pair is missing. If $\alpha=b$, that vertex has total degree four
and would require two missing incident pairs. Therefore $\alpha\ne b$.
All other vertices have total degree six, while these two have total degree
five, so the missing pair is precisely $\{\alpha,b\}$. Adding
$\alpha\to b$ makes a regular tournament. The completed Heawood incidences
give one common outneighbour for each pair.
\end{proof}

By the seven-vertex tournament classification in Lemma~\ref{lem:paley}, relabel
the quotient by $\mathbb Z_7$ so that its arcs have differences $1,2,4$, except
for one missing arc. A translation followed by multiplication by one of
$1,2,4$ sends that marked arc to $0\to1$ and preserves the three allowed
differences. The actual shore arcs are therefore
$p_r\to y_v$ at those differences, with only $p_0\to y_1$ missing.
The actual cut arcs are
\[
                    p_0\to\beta,\qquad\gamma\to y_1.
\]
Since $\beta$ is outside the whole head set, $\beta\in B_v$ implies
$\beta\ne y_v$. Similarly $\gamma\in B_v$ implies $\gamma\ne p_v$.

\subsection{Localizing the two actual cut endpoints}

Write $C(i_1,\ldots,i_k)$ for the actual cycle expanding the indicated legal
quotient cycle, using the full paths $S_{i_j}$. Suppose $\beta\in B_v$.
A starred cycle beginning $(0,v,\ldots)^*$ uses $p_0\to\beta$ followed by
the suffix of $S_v$ to $p_v$, instead of entering that path at $y_v$.
For $v=0$, the singleton $(0)^*$ means this actual cycle inside $B_0$.
The case $\beta=p_0$ is already a forbidden actual loop.

Table~\ref{tab:E-endpoints} excludes each $v\ne1$. Every unstarred step
has difference $1,2$ or $4$ and avoids $0\to1$.
\begin{table}[H]
\centering
\caption{Cycle-deletion obstructions for a boundary head in a bag $B_v$ with
$v\ne1$. A star indicates the actual boundary arc in place of the ordinary
entry arc.}\label{tab:E-endpoints}
\begin{tabular}{clll}
\toprule
$v$ & $H$ & $K$ & $L$\\
\midrule
0 & $(0)^*$ & $(1,2,3,4,5,6)$ & $(1,2,3,4,6)$\\
2 & $(1,3,4)$ & $(0,2,6)$ & $(0,2,6)^*$\\
3 & $(0,3,5)^*$ & $(1,2,4,6)$ & $(1,2,4)$\\
4 & $(1,2,6)$ & $(0,4,5)$ & $(0,4,5)^*$\\
5 & $(0,5,6)^*$ & $(1,2,3,4)$ & $(1,2,4)$\\
6 & $(0,6)^*$ & $(1,2,3,4)$ & $(1,2,4)$\\
\bottomrule
\end{tabular}
\end{table}
In each row $H$ avoids both $K,L$, whereas $K,L$ intersect and are distinct.
For $v=2,4$, their quotient sequences agree, but their actual edge sets differ
because $\beta\ne y_v$: one uses $p_0\to y_v$ and the other uses
$p_0\to\beta$. In the other rows their row-vertex sets already differ.
Thus every row contradicts Corollary~\ref{cor:triple}. It follows that
\[
                      \beta\in B_1\setminus\{y_1\}.
\]

Reverse all arcs and all seven return paths, and relabel indices by $i\mapsto1-i$.
The quotient again has differences $1,2,4$ and missing arc $0\to1$. Applying
the same outgoing-endpoint argument to the reversed incoming cut gives
\[
                      \gamma\in B_0\setminus\{p_0\}.
\]
This reversal exchanges old row and head endpoints, so their distinctness
conditions are preserved exactly.

\subsection{A fixed final cycle-deletion obstruction}

Let $H=C(2,4,5)$. Form $K$ by starting at $p_0$, taking
$p_0\to\beta$, following the suffix of $S_1$ to $p_1$, then using
$p_1\to y_3$, the path $S_3$, $p_3\to y_0$, and the full path $S_0$ back to
$p_0$. Form $L$ by following $p_1\to y_3$, $S_3$, $p_3\to y_0$, only the
prefix of $S_0$ up to $\gamma$, the cut arc $\gamma\to y_1$, and the full
path $S_1$ back to $p_1$.

The paths are simple because the bags are disjoint. The endpoint cases
$\beta=p_1$ or $\gamma=y_0$ merely make a suffix or prefix trivial.
Both $K,L$ avoid $H$, since they use only bags $B_0,B_1,B_3$. They intersect at
$p_1,p_3$, and their edge sets differ: $K$ contains $p_0$, while $L$ does not,
because $\gamma\ne p_0$. Corollary~\ref{cor:triple} gives the final contradiction.
This proves Proposition~\ref{prop:E}.

\section{Classifying a whole Heawood component}\label{sec:component}

\begin{proposition}\label{prop:C}
Under the standing assumptions, if the incidence graph of $D$ has a whole
Heawood component, then $D\cong T_7$.
\end{proposition}
\begin{proof}
Suppose there is such a component, with physical row labels $A$ and head labels
$Y$, each of size seven. Put $I=A\cap Y$, $P=A\setminus Y$, $Q=Y\setminus A$,
and $W=V(D)\setminus(A\cup Y)$. Choose an actual Hamilton factor $M$.

The selected edges outside the incidence component form disjoint $Q$-to-$P$
paths with interiors in $W$, covering $W$. There is no selected outside cycle
because $M$ is Hamiltonian. For an internal head label $h\in I$, identify it
with its physical row vertex. For a head $h\in Q$, identify it with the terminal
$P$-vertex of its selected outside path. These assignments give a bijection
$f:Y\to A$.

If $P=Q=\varnothing$, the physical set $A=Y$ has no actual arc to or from its
complement. Hamiltonicity therefore makes the complement empty. In this case
the same construction has only the trivial identifications just described.

For each $v\in I$, let its bag $B_v$ be the singleton $\{v\}$. For $v\in P$,
let $B_v$ be the selected path from $f^{-1}(v)\in Q$ to $v$, including both
endpoints. The bags are disjoint directed paths partitioning $V(D)$. Their last
vertices are the seven rows, and their first vertices are the seven heads.

Define a directed relation $R$ on the seven rows, allowing a loop at this
intermediate stage, by $u\to f(h)$ whenever $u^+h^-$ is an edge of the Heawood
component. Each row has three successors and each column three predecessors.
Every local perfect matching, with the fixed outside paths, expands to an
actual spanning factor. Hence its permutation on the seven rows must be one
seven-cycle, by $\allH$.

Every Heawood edge extends to a perfect matching, so $R$ has no loop. The
two-edge matching extension of Lemma~\ref{lem:heawood-extension} also forbids a
digon: its two independent incidence edges would extend to a matching whose
permutation is not a seven-cycle. The relation is therefore an oriented digraph
with 21 arcs on seven vertices, hence a regular tournament. Its distinct
outneighbour sets intersect in one vertex, since its incidence graph is Heawood.
By Lemma~\ref{lem:paley}, relabel this quotient by $\mathbb Z_7$ with steps
$1,2,4$.

Put $w_v=|B_v|$. A quotient cycle on a set $S$ expands to an actual cycle of
length $\sum_{v\in S}w_v$: each quotient arc goes from the last vertex of one
bag to the first vertex of the next. Disjoint quotient cycles expand to
vertex-disjoint actual cycles. Applying $\NoU$ to the seven triangle pairs of
Lemma~\ref{lem:triangle-pairs} gives~\eqref{eq:C-triangle-weights}. All bags
therefore have a common size $k$.

If $I\ne\varnothing$, a bag has size one, so $k=1$. A bag belonging to $P$ has
at least two vertices, and therefore $P=Q=\varnothing$. The seven singleton
bags then give $D=R\cong T_7$, as claimed.

It remains that $I=\varnothing$ and $k\geq2$. Write each bag in selected order
as $B_v=(v_0,v_1,\ldots,v_{k-1})$. Every head $v_0$ already has its full three
incoming arcs from the row vertices at the ends of bags. Thus no additional arc
from a nonterminal bag vertex can enter any bag head.

Fix a head $v_0$. Besides its selected edge $v_0\to v_1$, exact outdegree three
requires a distinct arc $v_0\to u_t$. The preceding indegree observation gives
$t\geq1$. If $u=v$, genuine difference from the selected edge gives $t\geq2$.
Choose $L_i$ containing $u,v$, or any $L_i$ through $v$ when $u=v$, and use the
disjoint partner $L'_i$. The latter expands to a cycle of length $3k$.

If $u=v$, shortcut the expanded cycle on $L_i$ using $v_0\to v_t$. It has
length $3k+1-t<3k$. If $u\ne v$ and $v\to u$ in the quotient, write the triangle
as $(v,u,r)$. The added arc, the suffix of $B_u$ from $u_t$, the whole bag $B_r$,
and the return to $v_0$ give a cycle of length $2k+1-t\leq2k<3k$.
If instead $u\to v$, the added arc, that suffix of $B_u$, and the actual arc
$u_{k-1}\to v_0$ give a cycle of length $k+1-t\leq k<3k$.

Each new cycle is simple and is contained in the bags indexed by $L_i$.
It is disjoint from the expanded triangle on $L'_i$ and has a different length.
This contradicts $\NoU$ in every case. Thus $v_0$ has no outgoing edge besides
its selected one, contradicting its exact outdegree three.
\end{proof}

\section{Proof of the classification theorem}\label{sec:completion}

\begin{proof}[Proof of Theorem~\ref{thm:classification}]
Suppose first that condition \textnormal{(i)} holds; equivalently, $D$ satisfies
$\allH$ and $\NoU$. A regular bipartite matching argument supplies a factor,
which is Hamiltonian, so $D$ is strongly connected. Lemma~\ref{lem:deletion}
and Corollary~\ref{cor:triple} therefore apply.
By Proposition~\ref{prop:global-motif}, an incidence component supplies a vertex
leaf, an edge shore, or a whole Heawood component. Propositions~\ref{prop:V}
and~\ref{prop:E} exclude both boundary configurations without using girth.
In the whole-component case, Proposition~\ref{prop:C} gives
$D\cong T_7$.

Conversely, suppose $D\cong T_7$. The incidence graph of $T_7$ is Heawood:
shifting every head label down by one changes the row neighbourhoods
$\{u+1,u+2,u+4\}$ into $\{u,u+1,u+3\}$. It is det-extremal by
\cite[Theorem~2.2]{Funk2003}, so all its perfect matchings have the same sign.
The step-one Hamilton cycle has sign $+1$. Since $T_7$ has no loop or digon,
a non-Hamiltonian factor on its seven vertices could only consist of a
triangle and a four-cycle; its sign would be $-1$, a contradiction.
Thus $\allH$ holds. Two vertex-disjoint cycles of different lengths in $T_7$
would likewise have lengths three and four and would form such a factor.
Hence $\NoU$ also holds, proving condition \textnormal{(i)}.
\end{proof}

\section*{Declarations}
\noindent\textbf{Funding.} No external funding was received for this work.

\smallskip\noindent\textbf{Competing interests.} The author declares no competing interests.

\smallskip\noindent\textbf{Data and code availability.} This theoretical study uses no external dataset. All new proofs and constructions are included in the article.

\smallskip\noindent\textbf{Author contributions.} The author is responsible for
the mathematical arguments and the preparation of the manuscript.

\appendix
\section{Proof of the cycle-deletion lemma}\label{app:deletion}

For completeness we reproduce, with the notation used here, the argument of
\cite[Lemma~2.1]{HieuTwoFactor}.

\begin{proof}[Proof of Lemma~\ref{lem:deletion}]
Let $C$ have length $s$ and put $X=D-C$. By $\NoU$, every cycle in $X$ has
length $s$. Fix a cyclic strong component $U$ of $X$. Every closed directed walk
in $U$ has length divisible by $s$, by decomposition into simple cycles.
Fixing a root gives a cyclic partition
\[
 U=L_0\mathbin{\dot\cup}\cdots\mathbin{\dot\cup}L_{s-1},
 \qquad E(D[U])\subseteq\bigcup_{i\in\Z_s}L_i\times L_{i+1}.
\]
Indeed, two root-to-vertex paths have congruent lengths modulo $s$, by appending
the same path back to the root. Every vertex of $U$ lies on an $s$-cycle, and
such a cycle meets each layer once. In particular, a vertex of $U$ outside an $s$-cycle
has at most one predecessor on that cycle.

We first prove an entry barrier. Suppose $x\in U$ has internal outdegree one,
and $K$ is a cycle in $U-x$. Every simple $C$-to-$x$ path whose interior avoids
$C$ must meet $K$. Otherwise take such a path $R$ avoiding $K$, starting at
$c\in C$. Exact outdegree three gives two distinct outgoing arcs of $x$ outside
$U$. If both heads lie on $C$, close $R$ through each and follow $C$ back to $c$.
The two simple cycles have different lengths, since their heads have different
distances to $c$ on $C$. Both avoid $K$, contrary to $\NoU$.

Otherwise an outside arc $x\to f$ enters the union $F$ of strict successor
components of $U$ in $X$. This set is successor-closed in $X$. Choose a longest
simple path in $D[F]$ starting at $f$, and call its last vertex $z$. Every
outneighbour of $z$ in $F$ is on that path. Two such neighbours would close
cycles of different lengths in $X$, so there is at most one. Consequently $z$
has at least two distinct heads on $C$. The original path $R$ avoids $F$, because
a vertex of $F$ cannot reach $U$ within $X$. Appending $x\to f$ and the path in
$F$, then closing through the two heads on $C$, again gives simple cycles of
different lengths both avoiding $K$. This proves the barrier.

We next show that $U-x$ is acyclic whenever the internal outdegree of $x$ is one.
Suppose otherwise. For each cycle $K\subseteq U-x$, put
\[
 T_K=\{v\in U-V(K):v\text{ reaches }x\text{ in }D[U-V(K)]\}.
\]
Length-zero paths are allowed, so $x\in T_K$. Every predecessor of $T_K$ in the
full digraph belongs to $T_K\cup V(K)$. For a predecessor in $U-V(K)$ this follows
by prepending its arc. For a predecessor $u\notin U$, choose a simple path from
$C$ to $u$ and retain its suffix after the last $C$-vertex, using the length-zero
path if $u\in C$. This suffix avoids $U$: otherwise its suffix from $U$ to $u$,
together with the arc back into $T_K$, would put $u$ in the same component $U$
of $X$. Appending a path in $T_K$ to $x$ violates the entry barrier. Thus an
outside predecessor is impossible.

Choose $K$ minimizing $|T_K|$, and write $T=T_K$. Each vertex of $T$ has at most
one predecessor on $K$, by the cyclic partition, and no predecessor elsewhere
outside $T$. Its indegree inside $T$ is at least two. Simplicity gives $|T|\geq3$.
After deleting $x$, the nonempty digraph $D[T-x]$ has minimum indegree at least
one, so it contains a cycle $L$. This cycle has length $s$, is disjoint from $K$,
and avoids $x$.

Every vertex of $K$ is reachable from $C$ by a path avoiding $T$. To see this,
take a simple $C$-to-$x$ path with interior outside $C$. Just before its first
entry into $T$ it lies on $K$. Retain the prefix up to its first $K$-vertex, and
then follow $K$ to the desired vertex.

No vertex of $K$ belongs to $T_L$. Such a vertex, joined to $C$ by the path just
constructed and then to $x$ within $U-V(L)$, would give a $C$-to-$x$ walk avoiding
$L$, hence a simple path contradicting the barrier for $L$. Every intermediate
vertex of a path witnessing membership in $T_L$ is itself in $T_L$. Thus that
path avoids $K$, and $T_L\subseteq T_K$. But $L\subseteq T_K$ and
$L\cap T_L=\varnothing$, so the inclusion is strict, contradicting minimality.
This proves that $U-x$ is acyclic.

Finally take a longest path in $D[U]$. Its last vertex has internal outdegree
one: it has an internal successor by strong connectivity, while two distinct
successors on the path would close cycles of different lengths. Call this
vertex $x$. Every cycle of $U$ contains $x$. If its layer contained another
vertex, a cycle through that vertex would also contain $x$ and would meet one
layer twice. Therefore that layer is a singleton. Every vertex of the preceding
layer has internal outdegree one, and so belongs to every cycle by the preceding
argument. An $s$-cycle meets that layer once, making it a singleton too. Continue
backwards around the cyclic partition. All $s$ layers are singletons, and their
permitted arcs give exactly one elementary $s$-cycle.
\end{proof}

\end{document}